\documentclass{amsart}
\usepackage{amssymb}
\usepackage{newunicodechar}
\newunicodechar{｜}{\ensuremath{\mid}}
\usepackage[hidelinks]{hyperref}
\newtheorem{theorem}{Theorem}[section]
\newtheorem{lemma}[theorem]{Lemma}
\newtheorem{proposition}[theorem]{Proposition}
\newtheorem{corollary}[theorem]{Corollary}
\newtheorem{question}[theorem]{Question}

\theoremstyle{definition}
\newtheorem{definition}[theorem]{Definition}

\theoremstyle{remark}

\newtheorem{example}[theorem]{Example}
\newtheorem{remark}[theorem]{Remark}

\numberwithin{equation}{section}
\DeclareMathOperator{\GKdim}{GKdim}
\DeclareMathOperator{\udim}{udim}
\DeclareMathOperator{\Ann}{Ann}
\DeclareMathOperator{\ann}{ann}

\DeclareMathOperator{\MinSpec}{MinSpec}
\DeclareMathOperator{\id}{id}
\DeclareMathOperator{\rank}{Rank}
\title[GK-homogeneity and minimal prime factors]{GK-homogeneity and minimal prime factors of noetherian Hopf algebras}
\makeatletter
\@namedef{subjclassname@2020}{\textup{2020} Mathematics Subject Classification}
\makeatother

\author{Wentao Zhao}
\author{Jingheng Zhou}

\address{Wentao Zhao: School of Mathematics,
Shanghai University of Finance and Economics, Shanghai 200433,
Shanghai, China}
\email{2025213182@stu.sufe.edu.cn}

\address{Jingheng Zhou: School of Mathematics,
Shanghai University of Finance and Economics, Shanghai 200433,
Shanghai, China}
\email{zhoujingheng@mail.shufe.edu.cn}

\begin{document}
\begin{abstract}
Let \(H\) be a left and right noetherian Hopf algebra over an arbitrary
field \(\Bbbk\). We prove that every nonzero one-sided ideal and every minimal prime
factor of \(H\) has the same Gelfand--Kirillov dimension as \(H\). These
results answer Brown and Goodearl's question on the dimensions of minimal
prime factors and the GK-homogeneity part of Brown's question on removing
the GK--Cohen--Macaulay hypothesis. The proof
uses a uniform lower bound for the dimension of the image of a
finite-dimensional right coideal \(W\) under left multiplication by
\(0\ne a\in H\). The bound is \(\dim_{\Bbbk}W/(t_ag)\), where \(t_a\) is
the tensor rank of \(\Delta(a)\) and \(g\) is the left Goldie dimension of
\(H\). For affine \(H\), we further show that \(H\) and every prime factor
arising in an affiliated series of the right regular module have
equivalent growth functions. In the semiprime case, the growth functions of
all minimal prime factors are comparable to that of \(H\) in each degree
with a common constant.
\end{abstract}
\maketitle

\section{Introduction}
Let \(G\) be an affine algebraic group over an algebraically closed field.
Translation identifies every irreducible component of \(G\) with the
component containing the identity~\cite{Waterhouse}. Thus the minimal prime factors of the
coordinate algebra \(\mathcal O(G)\) are isomorphic. In particular, they
have the same Gelfand--Kirillov dimension, which for a commutative affine
algebra agrees with its Krull dimension~\cite{KrauseLenagan}. This example suggests asking
which features of minimal prime factors are forced by a Hopf algebra
structure.

The broader study of finiteness properties of noetherian Hopf algebras
goes back to Brown and Goodearl's question on finite injective
dimension~\cite{BG1997} and to Brown's work on Hopf algebras
satisfying a polynomial identity (PI)~\cite{Brown1998}.
At the 2014 Oberwolfach workshop on infinite-dimensional Hopf algebras,
Brown and Goodearl asked whether the minimal prime factors of a noetherian
Hopf algebra over an algebraically closed field are Morita equivalent.
Their question on dimensions is the following.

\begin{question}[{Brown-Goodearl~\cite[Question~2(b)]{BG}}]
\label{q:minimal-prime-gk}
Let \(H\) be a noetherian Hopf algebra over an algebraically closed field.
Do all minimal prime factors of \(H\) have the same Gelfand--Kirillov
dimension?
\end{question}

Several affirmative answers to this question have been obtained under additional hypotheses. In 2003, Wu and Zhang showed that the answer is affirmative for affine noetherian PI Hopf algebras \cite{WuZhang2003}. In 2007, Goodearl and Zhang established Tauvel's height formula for a class of noetherian Hopf algebras satisfying certain ring-theoretic and filtration conditions, which in particular implies that all their minimal prime factors have the same GK-dimension \cite{GoodearlZhang2007}. Later, in 2009, Lu, Wu and Zhang obtained an affirmative answer for noetherian Hopf algebras admitting an exhaustive nonnegative filtration whose associated graded algebra is connected graded noetherian with enough normal elements \cite{LuWuZhang2009}. In 2014, Yakimov showed that Tauvel's height formula holds for all Hopf algebra quotients of the quantized coordinate algebras $R_q[G]$ whenever $q$ is not a root of unity, thereby providing further affirmative examples \cite{Yakimov2014}.

A related phenomenon is left and right GK-homogeneity, meaning that each
nonzero left or right ideal has the same GK dimension as the algebra.
Taylor derived equality of the GK dimensions
of the minimal prime factors from right GK-homogeneity in the setting of
affine noetherian algebras of finite GK dimension \cite{Taylor} . In the Hopf setting,
Brown and Couto proved left and right GK-homogeneity for affine
commutative-by-finite Hopf algebras~\cite{BrownCouto}.
In his 2026 report, Brown obtains GK-homogeneity and a quasi-Frobenius
Goldie quotient ring for affine noetherian Hopf algebras that are
Auslander--Gorenstein and GK--Cohen--Macaulay \cite{Brown}.
He asks whether both conclusions hold under the following hypotheses.

\begin{question}[{Brown~\cite[Question~4.6]{Brown}}]
\label{q:gk-homogeneity}
Let \(H\) be an affine noetherian Auslander--Gorenstein Hopf algebra over a
field. Is \(H\) left and right GK-homogeneous, and does it have a
quasi-Frobenius Goldie quotient ring?
\end{question}

We prove both GK-homogeneity and equality of the dimensions of the minimal
prime factors under the sole assumption that \(H\) is a left and right
noetherian Hopf algebra over a field \(\Bbbk\).
Theorem~\ref{thm:main} gives
\[
  \GKdim(I_H)=\GKdim H=\GKdim({}_H J),
  \qquad
  \GKdim(H/P)=\GKdim H,
\]
for every nonzero right ideal \(I\), nonzero left ideal \(J\), and minimal
prime \(P\) of \(H\). The statement applies over arbitrary fields and
allows \(H\) to be nonaffine or to have infinite GK dimension. It answers
Question~\ref{q:minimal-prime-gk} and the GK-homogeneity part of
Question~\ref{q:gk-homogeneity}.

To prove GK-homogeneity, we first estimate the dimension lost under left
multiplication by \(a\) on a finite-dimensional right coideal \(W\).
If \(H\) has injective antipode and finite left Goldie dimension
\(g=\udim({}_H H)\), Theorem~\ref{thm:coideal} gives
\[
  \dim_{\Bbbk}W\le t_ag\,\dim_{\Bbbk}(aW)
  \qquad(0\ne a\in H),
\]
where \(t_a\) is the tensor rank of \(\Delta(a)\). The coproduct and
antipode give a left \(H\)-linear map with free image of rank
\(\dim_{\Bbbk}(aW)\). The Goldie dimension bounds the number of
coordinates needed to detect this image. The constant is independent
of \(W\), so the estimate applies in every degree to the powers of a
finite-dimensional subcoalgebra.

Koppinen's uncertainty inequalities give an earlier instance of this bound.
Koppinen proved that
\[\dim_{\Bbbk} H\le t_a\dim_{\Bbbk}(aH)\] when \(H\) is finite-dimensional and \(H\) or \(H^*\) is pointed \cite{Koppinen}.
His filtration estimate also
yields the bound with coefficient \(t_a\) for each right coideal under
the same hypotheses \cite{Koppinen}. In the
commutative case, we shows that the above formula holds for arbitrary \(H\) in Proposition \ref{prop:commutative-coideal} by using a localisation argument.

To pass from right ideals to prime factors, we use Jategaonkar's Main
Lemma~\cite{Jategaonkar} to compare successive factors in an affiliated series. This gives
the dimension conclusion for every affiliated prime of the right regular
module, as shown in Lemma~\ref{lem:minimal}. If \(H\) is affine, let \(X\)
be a finite-dimensional generating subcoalgebra containing \(1_H\), and
write \(f(n)=\dim_{\Bbbk}X^n\) and \(f_P(n)=\dim_{\Bbbk}X_P^n\), where
\(X_P\) is the image of \(X\) in \(H/P\).
Theorem~\ref{thm:growth-minimal} proves that, for every prime \(P\)
occurring in any affiliated series of \(H_H\), there are \(K>0\) and an
integer \(m\ge1\) such that
\[
  f_P(n)\le f(n)\le K f_P(mn)\qquad(n\ge1).
\]
This includes the minimal primes and controls the growth functions even
when their GK dimensions are infinite. If \(H\) is semiprime, the
minimal prime factors satisfy this comparison with \(m=1\) and a single
\(K\) independent of \(P\) and \(X\) by
Corollary~\ref{cor:semiprime-filtered}.

Section~\ref{sec:prelim} recalls the coalgebra and ring-theoretic
preliminaries. Section~\ref{sec:estimate} proves the coideal estimate
and its refinement for commutative Hopf algebras.
Section~\ref{sec:main} establishes GK-homogeneity and compares the
growth of one-sided ideals, affiliated prime factors, and the quotient
by the prime radical. Section~\ref{sec:applications} treats right coideal
subalgebras and filtered dimensions of ideals and quotients.
It also adapts the coideal estimate to the algebras of groupoids with
finitely many objects, a class of weak Hopf algebras. The estimate controls the
part of a right coideal selected by the source idempotents of the
multiplier and yields GK-homogeneity for connected groupoid algebras.

\section{Preliminaries}\label{sec:prelim}

\subsection{Coalgebras and Hopf algebras}

Firstly, we will recall some classical facts about coalgebras and Hopf algebras, which can be found in \cite{Radford}.

A right coideal (left coideal) \(V\) of \( H\) is a subspace \(V\subseteq H\), satisfying \(\Delta(V)\subseteq V\otimes H\) (\(\Delta(V)\subseteq H\otimes V\), respectively).

For a coalgebra \(H\), write \(\Delta(c)=\sum_{(c)}c_{(1)}\otimes c_{(2)}\) for \(c\in H\). The left and right actions of \(H^*\) on \(H\) are given, for \(f\in H^*\), by
\[
f\rightharpoonup c=\sum_{(c)}c_{(1)}f(c_{(2)}),\qquad
c\leftharpoonup f=\sum_{(c)}f(c_{(1)})c_{(2)}.
\]
We write \(H^*\rightharpoonup c=\{f\rightharpoonup c:f\in H^*\}\) and \(c\leftharpoonup H^*=\{c\leftharpoonup f:f\in H^*\}\).
\begin{lemma}[{\cite[Proposition~2.3.5(b)--(c)]{Radford}}]\label{xxlem2.1}
    Let \(H\) be a coalgebra, $c$ be an element of \(H\), then \(H^*\rightharpoonup c\) is the right coideal generated by \(c\) while \(c\leftharpoonup H^*\) is the left coideal generated by \(c\), and those two spaces have the same dimension, i.e. 
\[\dim_{\Bbbk}(H^*\rightharpoonup c)=\dim_{\Bbbk}(c\leftharpoonup H^*)=\rank(\Delta(c)).\]
\end{lemma} 

Now let's consider the case of Hopf algebras.

Given a non-zero right coideal \(V\) of \(H\), since \(\varepsilon(V)\ne 0\), we can choose \(v\in V\) such that \(\varepsilon(v)=1\). Then we have
\[1_H=\varepsilon(v)1_H=\sum_{(v)}v_{(1)}S(v_{(2)})\in VH,\]
thus \(VH=H\) and if \(hV=0\) for some \(h\in H\), then \(h=0\). 
However, for the right annihilator of \(V\), we need the injectivity of the antipode \(S\) to get the following lemma.
\begin{lemma}\label{xxlem2.5}
    Let \(H\) be a Hopf algebra with an injective antipode \(S\) and \(V\) is a nonzero right coideal of \(H\), then the right annihilator of \(V\) is zero.
\end{lemma}
\begin{proof}
     Suppose \(z\in H\) such that \(Vz=0\). Then for any \(v\in V\), we have \(vz=0\). Choose \(v\in V\) such that \(\varepsilon(v)=1\). Then we have 
    \[S(z)=S(z)\varepsilon(v)=S(z)\sum_{(v)}S(v_{(1)})v_{(2)}=\sum_{(v)}S(v_{(1)}z)v_{(2)}=0.\]
    Since \(S\) is injective, we have \(z=0\).
\end{proof}

\begin{lemma}\label{lem:ann}
Let \(H\) be a Hopf algebra with injective antipode, and let \(V\subseteq H\) be a nonzero finite-dimensional right coideal. Then every finite-dimensional subspace \(W\subseteq H\) satisfies
\[
\dim_{\Bbbk} W\le (\dim_{\Bbbk} V)\dim_{\Bbbk}(VW).
\]
\end{lemma}
\begin{proof}
By Lemma~\ref{xxlem2.5}, the right annihilator of \(V\) is zero.
Set \(t=\dim_{\Bbbk} V\).
If \(v_1,\ldots,v_t\) is a basis of \(V\), the map \(W\to(VW)^t\), \(w\mapsto(v_1w,\ldots,v_tw)\), is injective.
Taking dimensions gives the required bound.
\end{proof}

\subsection{Goldie dimension and GK dimension}

Goldie dimension measures how many nonzero submodules a module can contain in direct sum \cite{Goldie1958}, see as follows.

\begin{definition}
Let \(A\) be a \(\Bbbk\)-algebra and \(M\) a left or right \(A\)-module.
The \emph{Goldie dimension}, also called the \emph{uniform dimension}, of \(M\) is
\[
\udim M
=\sup\bigl\{q\in\mathbb Z_{\ge 0}:
  M_1\oplus\cdots\oplus M_q\subseteq M
  \text{ for nonzero submodules }M_i\subseteq M\bigr\},
\]
where the sum is internal and the empty sum is allowed.
\end{definition}
The left and right Goldie dimensions of a unital algebra \(A\) are
\(\udim({}_A A)\) and \(\udim(A_A)\), respectively.

The growth invariant originates in the work of Gelfand and Kirillov on enveloping algebras~\cite{GelfandKirillov1966}.
We use the formulation for algebras and modules in \cite{KrauseLenagan}.

\begin{definition}
Let \(A\) be a unital \(\Bbbk\)-algebra and put
\[
\mathcal F(A)=\{F\subseteq A: F\text{ is a finite-dimensional }
  \Bbbk\text{-subspace and }1\in F\}.
\]
For \(F\in\mathcal F(A)\) and \(n\ge1\), set
\(F^n=\operatorname{span}_{\Bbbk}\{f_1\cdots f_n:f_i\in F\}\).
The \emph{Gelfand--Kirillov dimension} of \(A\) is
\[
\GKdim A=\sup_{F\in\mathcal F(A)}
   \limsup_{n\to\infty}\frac{\log\dim_{\Bbbk} F^n}{\log n}.
\]
For a nonzero finitely generated right module \(M_A\) or left module
\({}_A N\), choose a finite-dimensional generating subspace
\(Y\subseteq M\) or \(Z\subseteq N\), respectively. Define
\begin{align*}
\GKdim(M_A)&=\sup_{F\in\mathcal F(A)}
   \limsup_{n\to\infty}\frac{\log\dim_{\Bbbk}(YF^n)}{\log n},\\
\GKdim({}_A N)&=\sup_{F\in\mathcal F(A)}
   \limsup_{n\to\infty}\frac{\log\dim_{\Bbbk}(F^n Z)}{\log n}.
\end{align*}
\end{definition}

The algebra definition applies also to nonaffine algebras.
The module definitions are independent of the choice of generating subspace.

\begin{lemma}[{\cite[Corollary~7.3.7(a)]{Musson}}]\label{lem:bimodule}
Let \(A\) and \(B\) be \(\Bbbk\)-algebras and \({}_A M_B\) an \((A,B)\)-bimodule which is finitely generated and faithful on each side.
Then \(\GKdim A=\GKdim B\).
\end{lemma}

Let \(R\) be a left and right noetherian ring. For a nonzero right \(R\)-module \(M\), an \emph{affiliated submodule} is \(\Ann_M(P)=\{m\in M:mP=0\}\), where \(P\) is maximal among the annihilators of nonzero submodules of \(M\). Such a \(P\) is prime. An \emph{affiliated series} is a finite filtration \(0=M_0\subsetneq M_1\subsetneq\cdots\subsetneq M_n=M\) in which \(M_i/M_{i-1}\) is an affiliated submodule of \(M/M_{i-1}\) for each \(i\). The primes \(\ann_R(M_i/M_{i-1})\) are its \emph{affiliated primes}. For prime ideals \(P,Q\), a \emph{Jategaonkar link} \(P\rightsquigarrow Q\) exists if there is a two-sided ideal \(I\) with \(PQ\subseteq I\subsetneq P\cap Q\) for which \((P\cap Q)/I\) is torsion-free as a left \(R/P\)-module and as a right \(R/Q\)-module.

For Jategaonkar's Main Lemma \cite[\S6.1]{Jategaonkar}, we use the formulation in \cite[\S3.1]{BCM}. Let \(0\subsetneq U\subsetneq M\) be an affiliated series of a finitely generated right \(R\)-module, with \(U\) essential in \(M\). Write \(Q\) and \(P\) for the lower and upper affiliated primes, respectively. Choose \(M'\) with \(U\subsetneq M'\subseteq M\) such that \(I=\ann_R(M')\) is maximal among the annihilators of such submodules. The Main Lemma gives two alternatives.
\begin{enumerate}
\item[(a)] \(PQ\subseteq I\subsetneq P\cap Q\), and \((P\cap Q)/I\) is torsion-free as a left \(R/P\)-module and as a right \(R/Q\)-module. In this case \(I\) gives a link \(P\rightsquigarrow Q\).
\item[(b)] \(P\subsetneq Q\) and \(M'P=0\).
\end{enumerate}

\begin{lemma}\label{xxlem2.10}
Let \(R\) be a left and right noetherian \(\Bbbk\)-algebra.
If prime ideals \(P,Q\) of \(R\) are linked in the sense of Jategaonkar \cite[\S3.1]{BCM}, then
\begin{equation}\label{eq:link}
\GKdim(R/P)=\GKdim(R/Q).
\end{equation}
\end{lemma}
\begin{proof}
A link is represented by a nonzero bimodule which is finitely generated and torsion-free over \(R/P\) and \(R/Q\) on the respective sides; see \cite[\S3.1]{BCM}.
Since these factor rings are prime Goldie, this bimodule is faithful on both sides.
The assertion follows from Lemma~\ref{lem:bimodule}.
\end{proof}

\section{A uniform coideal estimate}\label{sec:estimate}

Let \(A\) be a \(\Bbbk\)-algebra, \(m\) is a positive integer. For \(J\subseteq\{1,\ldots,m\}\), let \(\pi_J\) denote the classical projection
\[
\pi_J:A^{\oplus m}\longrightarrow A^J,\qquad (a_1,\ldots,a_m)\longmapsto(a_j)_{j\in J},
\]
where \(A^{\oplus m}\) is the direct sum of \(m\) copies of \(A\) and \(A^J=A^{\oplus |J|}\).

\begin{lemma}\label{lem:projection}
If \(A\) has finite left Goldie dimension, i.e. \(g=\udim({}_A A)<\infty\), and let \(U\subseteq {}_A A^{\oplus m}\) be a left submodule which admits a left \(A\)-linear embedding \(U\hookrightarrow A^{\oplus r}\).
Then there exists a subset \(J\subseteq\{1,\ldots,m\}\) such that the map \(\pi_J|_U:U\to A^J\) is injective and \(|J|\le rg\).

Moreover, if \(B\subseteq A\) is a \(t\)-dimensional subspace and \(E\subseteq U\cap B^{\oplus m}\) is a \(\Bbbk\)-subspace, then \[\dim_{\Bbbk} E\le trg.\]
\end{lemma}
\begin{proof}
    Let \[\mathcal{T}=\{I\subseteq\{1,\ldots,m\}:\pi_I|_U \text{ is injective}\}.\] 
    
\(\mathcal{T}\) is nonempty because \(\pi_{\{1,\ldots,m\}}|_U\) is injective. Thus, 
let \(J\) be a minimal element of \(\mathcal{T}\) under inclusion.
For each \(j\in J\), let \(K_j=\ker(\pi_{J\setminus\{j\}}|_U)\).
If \(K_j=0\), then \(\pi_{J\setminus\{j\}}|_U\) is injective, contradicting the minimality of \(J\). Thus \(K_j\ne 0\) for each \(j\in J\).
For each \(j\in J\), the image \(\pi_J(K_j)\) is supported in the \(j\)-th coordinate. Since \(\pi_J|_U\) is injective, the submodules \(K_j\) form an internal direct sum in \(U\).
Hence \[|J|\le\udim _A U\le\udim( _A A^{\oplus r})=rg.\]

Restricting \(\pi_J\) to \(E\) gives an injection \(E\hookrightarrow B^J\), whence \(\dim_{\Bbbk} E\le t|J|\le trg\).
\end{proof}

We apply the coordinate projection lemma to bound the dimension of a right coideal in terms of its image under left multiplication.

\begin{theorem}\label{thm:coideal}
Let \(H\) be a Hopf \(\Bbbk\)-algebra with injective antipode and finite left Goldie dimension \(g=\udim({}_H H)\).
For \(0\ne a\in H\), let \(t_a\) denote the tensor rank of \(\Delta(a)\).
Then
\[
\dim_{\Bbbk} W\le t_a g\dim_{\Bbbk}(aW)
\]
for every finite-dimensional right coideal \(W\) of \(H\).
\end{theorem}

\begin{proof}
The case \(W=0\) is immediate. Set \(V=H^*\rightharpoonup a\), \(L=a\leftharpoonup H^*\), and \(D=VW\).
The tensor \(\Delta(a)\) belongs to \(V\otimes L\). By Lemma~\ref{xxlem2.1}, \(V\) is a nonzero right coideal and \(\dim_{\Bbbk}L=t_a\).

On \(H\otimes H\), let \(H\) act by left multiplication on the second tensor factor and define the left \(H\)-linear map \(\varphi:H\otimes H\to H\otimes H\), 
\[
\varphi(x\otimes h)=\sum_{(x)}x_{(1)}\otimes hS(x_{(2)}).
\]
Its inverse is
\[
\varphi^{-1}(x\otimes h)=\sum_{(x)}x_{(1)}\otimes hS^2(x_{(2)}).
\]
Indeed, 
\begin{align*}
    \varphi^{-1}(\varphi(x\otimes h))&=
    \varphi^{-1}(\sum_{(x)}x_{(1)}\otimes hS(x_{(2)}))\\
    &= \sum_{(x)}x_{(1)}\otimes hS(x_{(3)})S^2(x_{(2)})\\
    &=\sum_{(x)}x_{(1)}\otimes hS(S(x_{(2)})x_{(3)})=x\otimes h.
\end{align*}
Similarly, \(\varphi(\varphi^{-1}(x\otimes h))=x\otimes h\). Since \(W\) is a right coideal, \(\varphi\) and \(\varphi^{-1}\)  send \(W\otimes H\) to itself.  

Define a left \(H\)-linear map \(\psi_a:W\otimes H\to D\otimes H\) by
\[
\psi_a(w\otimes h)=\sum_{(a)}a_{(1)}w\otimes hS(a_{(2)}).
\]
Then
\[
\psi_a(\varphi(w\otimes h))
=\sum_{(a),(w)}a_{(1)}w_{(1)}\otimes hS(a_{(2)}w_{(2)})
=\varphi(aw\otimes h).
\]
Thus \(U=\operatorname{Im}\psi_a=\varphi(aW\otimes H)\) is a free left \(H\)-submodule of \(D\otimes H\) of rank \(r=\dim_{\Bbbk}(aW)\), since \(\varphi\) is a left \(H\)-module isomorphism.

Let \(E=\psi_a(W\otimes1_H)\). If \(\psi_a  (w\otimes1_H)=0\), then injectivity of \(S\) gives
\[
\sum_{(a)}a_{(1)}w\otimes a_{(2)}=0.
\]
For each \(f\in H^*\), applying \(\id\otimes f\) to the displayed identity gives \((f\rightharpoonup a)w=0\), hence \(Vw=0\). By Lemma~\ref{xxlem2.5}, this implies \(w=0\), so \(\dim_{\Bbbk}E=\dim_{\Bbbk}W\). Moreover, \(E\subseteq D\otimes S(L)\) and \(\dim_{\Bbbk}S(L)=t_a\). 

Choose a basis of \(D\), then we can identify \(D\otimes H\) with \(H^{\oplus\dim_{\Bbbk}D}\) and \(D\otimes S(L)\) with \(S(L)^{\oplus\dim_{\Bbbk}D}\). By Lemma~\ref{lem:projection}, we have
\[
\dim_{\Bbbk}W=\dim_{\Bbbk}E\le t_a rg=t_a g\dim_{\Bbbk}(aW).
\]
\end{proof}

\begin{example}
The bound in Theorem~\ref{thm:coideal} is attained even when \(g=1\). Suppose \(\operatorname{char}\Bbbk=p>0\), let \(G=C_p=\langle x\rangle\), and take \(W=\Bbbk G\). Since \(\Bbbk[y]/(y^p)\cong \Bbbk G\) given by \(y\mapsto x-1\), the ideals of \(\Bbbk G\) form a chain. Thus the left
Goldie dimension of \(\Bbbk G\) is \(1\). Let
\[
a=\sum_{j=0}^{p-1}x^j.
\]
Since \(\Delta(a)=\displaystyle\sum_{j=0}^{p-1}x^j\otimes x^j\), \(t_a=p\). Also, \(ax^j=a\) for every \(0\le j<p\), so \(aW=\Bbbk a\). Hence
\[
\dim_{\Bbbk}W=p=t_a g\,\dim_{\Bbbk}(aW).
\]
\end{example}

For commutative Hopf algebras, localisation gives a bound involving only \(t_a\).

\begin{proposition}\label{prop:commutative-coideal}
Let \(H\) be a commutative Hopf \(\Bbbk\)-algebra and let \(0\ne a\in H\). Then every non-zero finite-dimensional right coideal \(W\subseteq H\) satisfies
\[
\dim_{\Bbbk}W\le t_a\dim_{\Bbbk}(aW),
\]
where \(t_a\) is the tensor rank of \(\Delta(a)\).
\end{proposition}
\begin{proof}
The antipode of a commutative Hopf algebra is involutive. We use the constructions in the proof of Theorem~\ref{thm:coideal} up to the application of Lemma~\ref{lem:projection}. In the notation of that proof, put \(B=S(L)\), \(d=\dim_{\Bbbk}D\), and \(r=\dim_{\Bbbk}(aW)\). Then \(\dim_{\Bbbk}B=t_a\), \(\dim_{\Bbbk}E=\dim_{\Bbbk}W\), and \(E\subseteq U\cap B^{\oplus d}\).

Since \(V\) and \(W\) are right coideals and \(\Delta\) is multiplicative, \(D=VW\) is a right coideal. Hence \(\varphi\) and \(\varphi^{-1}\) preserve \(D\otimes H\). 
Choose a vector space complement \(C\) of \(aW\) in \(D\). Then
\[
D\otimes H=\varphi(D\otimes H)=U\oplus\varphi(C\otimes H),
\]
where \(U\) is free of rank \(r\) as a left \(H\)-module.

For each maximal ideal \(\mathfrak m\) of \(H\), the inclusion
\(U_{\mathfrak m}\hookrightarrow H_{\mathfrak m}^{\oplus d}\) is split.
With respect to a basis of \(U_{\mathfrak m}\), let
\(A\in M_{d\times r}(H_{\mathfrak m})\) represent this inclusion.
Since \(A\) has a left inverse, the Cauchy--Binet formula shows that its
\(r\times r\) minors generate the unit ideal. As \(H_{\mathfrak m}\) is
local, at least one minor is a unit. The corresponding set
\(J\subseteq\{1,\ldots,d\}\) of \(r\) row indices gives an isomorphism
\begin{equation}\label{eq3.1}
\pi_J|_{U_{\mathfrak m}}:U_{\mathfrak m}\xrightarrow{\sim}
H_{\mathfrak m}^{\oplus r}.
\end{equation}

Write \(\lambda_{\mathfrak m}:H\to H_{\mathfrak m}\) for the localisation
map. Every nonzero \(b\in B\) survives localisation at a maximal ideal
containing \(\ann_H(b)\), so
\[
B\cap\bigcap_{\mathfrak m\in\operatorname{MaxSpec}H}
\ker\lambda_{\mathfrak m}=0.
\]
By finite-dimensionality of \(B\), finitely many maximal ideals
\(\mathfrak m_1,\ldots,\mathfrak m_s\) suffice. With
\(\lambda_j=\lambda_{\mathfrak m_j}\), we have
\[
B\cap\bigcap_{j=1}^s\ker\lambda_j=0.
\]
Let
\[B_0=B,\qquad B_j=B_{j-1}\cap\ker\lambda_j,\qquad E_j=E\cap B_j^{\oplus d}.\]
The coordinatewise localisation map
\(\lambda_j^{\oplus d}:H^{\oplus d}\to H_{\mathfrak m_j}^{\oplus d}\)
sends \(E_{j-1}\) into \(U_{\mathfrak m_j}\), and
\begin{align*}
\ker(\lambda_j^{\oplus d}|_{E_{j-1}})
&=E_{j-1}\cap(\ker\lambda_j)^{\oplus d}\\
&=E\cap B_{j-1}^{\oplus d}
\cap(\ker\lambda_j)^{\oplus d}\\
&=E\cap(B_{j-1}\cap\ker\lambda_j)^{\oplus d}\\
&=E\cap B_j^{\oplus d}=E_j.
\end{align*}
Thus, 
\[E_{j-1}/E_j\cong \lambda_j^{\oplus d}(E_{j-1})\subseteq U_{\mathfrak m_j}.\]

The coordinate projection in \eqref{eq3.1} for \(\mathfrak m_j\)
embeds \(E_{j-1}/E_j\) into \(\lambda_j(B_{j-1})^{\oplus r}\). Thus
\[
\dim_{\Bbbk}(E_{j-1}/E_j)
\leq r \dim_{\Bbbk} \lambda_j(B_{j-1}) = r\bigl(\dim_{\Bbbk}B_{j-1}-\dim_{\Bbbk}B_j\bigr)
\]
since \(B_{j-1}/B_j\cong \lambda_j(B_{j-1})\).
Summing over \(j\) and using \(B_s=0\) gives
\[
\dim_{\Bbbk}W=\dim_{\Bbbk}E\le r\dim_{\Bbbk}B=t_a\dim_{\Bbbk}(aW).\qedhere
\]
\end{proof}

\section{GK-homogeneity and minimal prime factors}\label{sec:main}

The estimate is uniform in the choice of right coideal. Applying it to powers of finite-dimensional subcoalgebras gives the growth comparison for right ideals.

\begin{proposition}\label{prop:right}
Let \(H\) be a Hopf algebra with injective antipode and finite left uniform dimension.
Then every nonzero finitely generated right ideal \(I\subseteq H\) satisfies \(\GKdim(I_H)=\GKdim H\).
\end{proposition}
\begin{proof}
Fix \(0\ne a\in H\) and let \(t_a\) be the rank of \(\Delta(a)\), \(g=\udim( _H H)\). 
Let \(F\subseteq H\) be an arbitrary finite-dimensional subspace containing \(1_H\), by the fundamental theorem of coalgebras, it will generate a finite-dimensional subcoalgebra \(X\subseteq H\).

Let \(X^n=\operatorname{span}_{\Bbbk}\{x_1\cdots x_n｜x_i\in X\}\). Since \(\Delta\) is multiplicative and \(\Delta(X)\subseteq X\otimes X\), we have \(\Delta(X^n)\subseteq X^n\otimes X^n\). Thus \(X^n\) is a finite-dimensional subcoalgebra of \(H\) and hence a right coideal of \(H\).
By Theorem~\ref{thm:coideal},
\[\dim_{\Bbbk} X^n\leq t_a g \dim_{\Bbbk}(aX^n).\]
 Thus, there exists a constant \(K_a=t_a g\), independent of both \(F\) and \(n\), such that
\begin{equation}\label{eq:bound}
K_a^{-1}\dim_{\Bbbk} X^n\le \dim_{\Bbbk}(aX^n)\le\dim_{\Bbbk} X^n.
\end{equation}

Since \(F^n\subseteq X^n\) and \(K_a\) is independent of \(n\) and \(F\), \eqref{eq:bound} implies
\begin{align*}
\limsup_{n\to\infty}\frac{\log\dim_{\Bbbk} F^n}{\log n}
&\leq \limsup_{n\to\infty}\frac{\log\dim_{\Bbbk} X^n}{\log n}\\
&=\limsup_{n\to\infty}\frac{\log\dim_{\Bbbk}(aX^n)}{\log n}\\
&\leq \GKdim((aH)_H).
\end{align*}
The final inequality holds because \(\Bbbk a\) is a finite-dimensional generating subspace of \(aH\). 
Taking the supremum over \(F\) gives \(\GKdim H\le\GKdim((aH)_H)\).
The reverse inequality follows from \(aH\subseteq H\). Thus
\begin{equation}\label{eq:cyclic}
\GKdim((aH)_H)=\GKdim H.
\end{equation}
For any nonzero finitely generated right ideal \(I\), choose \(0\ne a\in I\).
Since \(aH\subseteq I\subseteq H\), monotonicity yields \(\GKdim(I_H)=\GKdim H\).
\end{proof}
For noetherian Hopf algebras, the same comparison applies to left ideals by passing to the opposite and coopposite Hopf algebra.

\begin{corollary}\label{cor:homogeneity}
If \(H\) is a left and right noetherian Hopf algebra, then every nonzero right ideal \(I\) and every nonzero left ideal \(J\) satisfy \(\GKdim(I_H)=\GKdim H=\GKdim({}_H J)\).
\end{corollary}
\begin{proof}
    Since \(H\) is left and right noetherian, it has an injective antipode \cite{Skryabin,Goodearl} and has a finite uniform dimension. By Proposition~\ref{prop:right}, \(\GKdim(I_H)=\GKdim H\) for every nonzero right ideal \(I\subseteq H\).
    
    As for left ideals, apply the same proposition to \(H^{\mathrm{op},\mathrm{cop}}\), which is a Hopf algebra with the same antipode \(S\).
\end{proof}

We now pass from right ideals to minimal prime factors. Taylor established the corresponding implication from right GK-homogeneity in the setting of affine noetherian algebras of finite GK dimension. The following proof uses affiliated series and links and also applies to algebras of infinite GK dimension.

\begin{lemma}[{cf.~\cite[Lemma~5.3.12]{Taylor}}]\label{lem:minimal}
Let \(R\) be a left and right noetherian \(\Bbbk\)-algebra.
Suppose every nonzero right ideal \(I\subseteq R\) satisfies \(\GKdim(I_R)=d:=\GKdim R\).
Then \(\GKdim(R/P)=d\) for every prime \(P\) occurring in any
affiliated series of \(R_R\), and in particular for every \(P\in\MinSpec R\).
\end{lemma}
\begin{proof}
The noetherian module \(R_R\) admits an affiliated series. Fix such a series
\begin{equation}\label{eq:series}
0=I_0\subsetneq I_1\subsetneq\cdots\subsetneq I_s=R
\end{equation}
with affiliated primes \(P_j=\ann_R(I_j/I_{j-1})\) for \(1\le j\le s\).
Then \(I_jP_j\subseteq I_{j-1}\) for each \(j\), and \(P_sP_{s-1}\cdots P_1=0\).
Since \(I_1\ne 0\), \(I_1P_1=0\), and \(I_1\) is a finitely generated right \(R/P_1\)-module, we have
\begin{equation}\label{eq:first}
d=\GKdim((I_1)_R)\le\GKdim(R/P_1)\le d.
\end{equation}

If \(P\) is a minimal prime of \(R\), primality implies \(P_j\subseteq P\) for at least one \(j\). Meanwhile, since \(P_j\) is prime and \(P\) is minimal, \(P_j=P\).
Thus every minimal prime occurs among the affiliated primes of any such series.

Suppose that some affiliated series contains a prime \(P_i\) with \(\GKdim(R/P_i)<d\).
Choose such a series for which the least index \(j\) satisfying
\(\GKdim(R/P_j)<d\) is as small as possible.
By \eqref{eq:first}, \(j\ge2\).
Set \(P=P_{j-1}\), \(Q=P_j\), \(M=I_j/I_{j-2}\) and \(U=I_{j-1}/I_{j-2}\).
Then \(0\subsetneq U\subsetneq M\) is a two-step affiliated series with \(U=\Ann_M(P)\) and \(UP=0=(M/U)Q\). Moreover, its affiliated primes are \(P\) and \(Q\), respectively.
In particular,
\begin{equation}\label{eq:comparison}
\GKdim(R/P)=d,\qquad \GKdim(R/Q)<d.
\end{equation}

If \(U\) is essential in \(M\), choose a submodule \(M'\) with \(U\subsetneq M'\subseteq M\) such that \(\ann_R(M')\) is maximal among the annihilators of such submodules. This is possible by the ascending chain condition on two-sided ideals. In \(M'\), the submodule \(U\) is still essential and satisfies \(U=\Ann_{M'}(P)\). The nonzero submodule \(M'/U\) of \(M/U\) has annihilator \(Q\). Hence the normalised series has lower affiliated prime \(P\) and upper affiliated prime \(Q\). Jategaonkar's Main Lemma gives \(Q\subsetneq P\) or \(Q\rightsquigarrow P\).
In the first case the natural surjection \(R/Q\twoheadrightarrow R/P\) gives \(\GKdim(R/Q)\ge\GKdim(R/P)=d\).
In the second case, by Lemma~\ref{xxlem2.10}, \(\GKdim(R/Q)=\GKdim(R/P)=d\).
Both contradict \eqref{eq:comparison}.

If \(U\) is not essential in \(M\), choose a nonzero submodule \(L\subseteq M\) with \(L\cap U=0\).
Then \(L\) could be regarded as a submodule of \(M/U\).
Since every nonzero submodule of the affiliated module \(M/U\) has annihilator \(Q\), \(\ann_R(L)=Q\).
Viewing \(M\) inside \(N:=R/I_{j-2}\), we obtain a nonzero submodule of \(N\) with annihilator \(Q\).
Choose a maximal annihilator \(T\) of a nonzero submodule of \(N\) with \(Q\subseteq T\). It is an affiliated prime, and \(\Ann_N(T)\ne0\) is an affiliated submodule.
Since \(R/T\) is a quotient of \(R/Q\), 
\[\GKdim(R/T)\le\GKdim(R/Q)<d.\]
Retain the first \(j-2\) terms of \eqref{eq:series} and take the inverse image of \(\Ann_N(T)\) as the next term.
Then extend to a full affiliated series of \(R_R\).
This produces an affiliated prime \(T\) in position \(j-1\) with \(\GKdim(R/T)<d\), contradicting the choice of \(j\).

Hence \(\GKdim(R/P)=d\) for every prime \(P\) occurring in any affiliated
series of \(R_R\). By the product argument above, this includes every minimal
prime of \(R\).
\end{proof}

Corollary~\ref{cor:homogeneity} and Lemma~\ref{lem:minimal} together give the main theorem.

\begin{theorem}\label{thm:main}
Let \(H\) be a left and right noetherian Hopf algebra over a field \(\Bbbk\). Then
\begin{equation}\label{eq:homogeneity}
\GKdim(I_H)=\GKdim H=\GKdim({}_H J)
\end{equation}
for every nonzero right ideal \(I\subseteq H\) and every nonzero left ideal \(J\subseteq H\), and
\begin{equation}\label{eq:minimal}
\GKdim(H/P)=\GKdim H
\end{equation}
for every minimal prime ideal \(P\) of \(H\).
\end{theorem}

\begin{proof}[Proof of Theorem~\ref{thm:main}]
Corollary~\ref{cor:homogeneity} gives \eqref{eq:homogeneity}.
Applying Lemma~\ref{lem:minimal} with \(R=H\) gives \eqref{eq:minimal}.
\end{proof}

For affine \(H\), the coideal estimate also compares the growth of \(H\)
with that of its affiliated prime factors. For a generating subspace \(X\)
as in the theorem below, write \(f(n)=\dim_{\Bbbk}X^n\) and
\(f_P(n)=\dim_{\Bbbk}X_P^n\), where \(X_P\) is the image of \(X\) in \(H/P\).
For growth functions \(u\) and \(v\), write \(u\preccurlyeq v\) if there
exist \(K>0\) and an integer
\(m\ge1\) such that \(u(n)\le K v(mn)\) for all \(n\ge1\).
Write \(u\sim v\) if \(u\preccurlyeq v\) and \(v\preccurlyeq u\).

\begin{theorem}\label{thm:growth-minimal}
Let \(H\) be an affine left and right noetherian Hopf \(\Bbbk\)-algebra, and let \(X\) be a finite-dimensional subcoalgebra containing \(1_H\) and generating \(H\) as an algebra. For every prime \(P\) occurring in any
affiliated series of \(H_H\), there exist a constant \(K>0\) and an integer
\(m\ge1\) such that
\[
\dim_{\Bbbk}\bigl((X^n+P)/P\bigr)
\le \dim_{\Bbbk}X^n
\le K\,\dim_{\Bbbk}\bigl((X^{mn}+P)/P\bigr)
\qquad(n\ge1).
\]
Equivalently, \(f_P\sim f\) for every such prime \(P\). In particular,
this holds for every \(P\in\MinSpec H\).
\end{theorem}
\begin{proof}
The quotient maps give \(f_P\le f\), and \(f_P\le f_Q\) whenever
\(Q\subseteq P\).

Suppose \(Q\rightsquigarrow P\). As in the proof of Lemma~\ref{xxlem2.10}, the link gives an \((H/Q,H/P)\)-bimodule \(M\) that is finitely generated and faithful on both sides. Let \(u_1,\ldots,u_r\) be a basis of a finite-dimensional right generating subspace \(U\) of \(M\). Since \(X_P\) generates \(H/P\) and contains its unit, there is an integer \(d\ge1\) with \(X_Q U\subseteq U X_P^d\). Iterating gives \(X_Q^n U\subseteq U X_P^{dn}\). The map \(b\mapsto(bu_1,\ldots,bu_r)\) is injective on \(H/Q\) by left faithfulness and right generation. Its restriction to \(X_Q^n\) therefore gives
\[
f_Q(n)\le r\dim_{\Bbbk}(U X_{P}^{dn})\le r^2 f_P(dn).
\]
Applying the same argument with a left generating subspace of \(M\) gives \(f_P\preccurlyeq f_Q\).

Let \(0=I_0\subsetneq I_1\subsetneq\cdots\subsetneq I_s=H\) be an affiliated series of \(H_H\), with affiliated primes \(P_j\). Take \(0\ne a\in I_1\). Since \(aP_1=0\), left multiplication by \(a\) on \(X^n\) factors through \(X_{P_1}^n\). The noetherian hypothesis gives an injective antipode and finite left Goldie dimension \(g\), as in Corollary~\ref{cor:homogeneity}. Each \(X^n\) is a right coideal, so Theorem~\ref{thm:coideal} gives
\[
f(n)\le t_ag\dim_{\Bbbk}(aX^n)\le t_ag f_{P_1}(n).
\]
In particular, \(f\preccurlyeq f_{P_1}\) for the first prime of every affiliated series.

Suppose there is an affiliated series with an index \(j\) such that \(f\not\preccurlyeq f_{P_j}\), and choose such a series with the smallest possible first index \(j\). Then \(j\ge2\). Set \(P=P_{j-1}\), \(Q=P_j\), \(M=I_j/I_{j-2}\), and \(U=I_{j-1}/I_{j-2}\). If \(U\) is essential in \(M\), the normalisation in the proof of Lemma~\ref{lem:minimal} gives \(Q\subsetneq P\) or \(Q\rightsquigarrow P\). Either case gives \(f_P\preccurlyeq f_Q\), so \(f\preccurlyeq f_P\preccurlyeq f_Q\), a contradiction.

If \(U\) is not essential in \(M\), a nonzero submodule of \(M\) disjoint from \(U\) has annihilator \(Q\). As in the proof of Lemma~\ref{lem:minimal}, one can then choose a maximal annihilator \(T\supseteq Q\) of a nonzero submodule of \(H/I_{j-2}\) and take the inverse image of \(\Ann_{H/I_{j-2}}(T)\) as the next term of the series. This produces an affiliated prime \(T\) in position \(j-1\). Since \(f_T\le f_Q\), we have \(f\not\preccurlyeq f_T\), again a contradiction.

Thus \(f\preccurlyeq f_P\) for every affiliated prime in every such series. Every minimal prime occurs in an affiliated series by the product argument in Lemma~\ref{lem:minimal}, so the result follows.
\end{proof}

\begin{remark}
The constants $K$ and $m$ in Theorem~\ref{thm:growth-minimal}
can be chosen independently of the minimal prime ideal $P$.
Indeed, since $H$ is noetherian, it has only finitely many
minimal prime ideals. For each $P\in\operatorname{MinSpec}H$,
let $K_P>0$ and $m_P\geq 1$ be the constants given by
the theorem. Set
\[
K=\max_{P\in\operatorname{MinSpec}H}K_P,
\qquad
m=\max_{P\in\operatorname{MinSpec}H}m_P.
\]
Since each $f_P$ is nondecreasing, we have
\[
f_P(n)\leq f(n)\leq K_Pf_P(m_Pn)\leq Kf_P(mn)
\]
for all $P\in\operatorname{MinSpec}H$ and $n\geq 1$.
Thus the growth comparison is uniform over all minimal
prime factors of $H$.
\end{remark}

The same coideal estimate compares the growth of a nonzero one-sided ideal
with that of \(H\) in each degree.

\begin{proposition}\label{prop:ideal-growth}
Let \(H\) and \(X\) be as in Theorem~\ref{thm:growth-minimal}. Let \(I\)
be a nonzero right ideal of \(H\), let \(Y\subseteq I\) be a finite-dimensional
right generating subspace, and choose \(0\ne a\in Y\). For any integer
\(\ell\ge1\) with \(Y\subseteq X^\ell\), one has
\[
\frac{\dim_{\Bbbk}X^n}{t_ag}
\le \dim_{\Bbbk}(YX^n)
\le \dim_{\Bbbk}X^{n+\ell}
\le (\dim_{\Bbbk}X^\ell)\dim_{\Bbbk}X^n
\qquad(n\ge1),
\]
where \(g=\udim({}_H H)\). In particular, the growth function
\(n\mapsto\dim_{\Bbbk}(YX^n)\) is equivalent to
\(n\mapsto\dim_{\Bbbk}X^n\). For a nonzero left ideal and a finite-dimensional
left generating subspace \(Y\), the corresponding bounds hold for
\(\dim_{\Bbbk}(X^nY)\) with \(g=\udim(H_H)\).
\end{proposition}
\begin{proof}
The lower bound follows from \eqref{eq:bound} and \(aX^n\subseteq YX^n\).
Since \(X\) generates \(H\) and contains \(1_H\), some \(X^\ell\) contains
\(Y\). Then \(YX^n\subseteq X^{n+\ell}\), and the multiplication map
\(X^\ell\otimes X^n\to X^{n+\ell}\) is surjective. For left ideals, apply
the right ideal estimate to \(H^{\mathrm{op},\mathrm{cop}}\). Reversing the
coproduct preserves \(t_a\), and \(X\) remains a generating subcoalgebra.
\end{proof}

At finite GK dimension, the GK dimension of a prime factor detects
whether its defining prime is minimal.

\begin{corollary}\label{cor:affiliated-minimal}
Let \(H\) be a left and right noetherian Hopf algebra with
\(d=\GKdim H<\infty\). For a prime ideal \(P\) of \(H\),
\[
P\in\MinSpec H\quad\Longleftrightarrow\quad\GKdim(H/P)=d.
\]
Moreover, the set of primes occurring in any affiliated series of
\(H_H\) is exactly \(\MinSpec H\).
\end{corollary}
\begin{proof}
Theorem~\ref{thm:main} gives the forward implication. If \(P\) is
nonminimal, choose a minimal prime \(Q\subsetneq P\) and set \(R=H/Q\).
By Goldie's theorem~\cite{Goldie1958}, the nonzero ideal \(P/Q\) of the
prime noetherian ring \(R\) contains a regular element \(c\).
The natural surjection \(R/Rc\to H/P\) of left \(R\)-modules and the
estimate for a quotient by a regular element
\cite[Theorem~7.3.4 and Corollary~7.3.5]{Musson} give
\[
\GKdim(H/P)\le\GKdim({}_R(R/Rc))\le\GKdim(H/Q)-1=d-1.
\]
The final assertion follows from Lemma~\ref{lem:minimal} and
Corollary~\ref{cor:homogeneity}.
\end{proof}

\begin{remark}
Let \(H\) and \(X\) be as in Theorem~\ref{thm:growth-minimal} and write
\(N=\bigcap_{P\in\MinSpec H}P\) for the prime radical. Set
\(f_{H/N}(n)=\dim_{\Bbbk}((X^n+N)/N)\). For each \(P\in\MinSpec H\), the
quotient maps give \(f_P(n)\le f_{H/N}(n)\le f(n)\), so
\(f_{H/N}\sim f\) by Theorem~\ref{thm:growth-minimal}. In fact, take
the first prime \(P_1\) of an affiliated series of \(H_H\) and
\(0\ne a\in I_1\), as in the proof of that theorem. Since \(N\subseteq P_1\),
the bound for \(P_1\) gives
\[
f_{H/N}(n)\le f(n)\le t_ag\,f_{P_1}(n)\le t_ag\,f_{H/N}(n)
\qquad(n\ge1).
\]
In particular, the quotient algebra \(H/N\) has \(\GKdim(H/N)=\GKdim H\).
\end{remark}

\section{Applications of the coideal estimate}\label{sec:applications}

In this section, we will apply the coideal estimate to right coideal subalgebras, right ideals and the groupoid algebras.

\subsection{Growth over right coideal subalgebras}

The argument of Proposition~\ref{prop:right} extends to right coideal
subalgebras. For commutative \(H\), Proposition~\ref{prop:commutative-coideal}
supplies the required estimate.

\begin{proposition}\label{prop:coideal-subalgebra-growth}
Let \(H\) be a Hopf algebra and let \(A\subseteq H\) be a right coideal
subalgebra containing \(1_H\). Assume that \(H\) has injective antipode and
finite left Goldie dimension, or that \(H\) is commutative. Then for each
\(0\ne a\in H\),
\[
\GKdim((aA)_A)=\GKdim A.
\]
In particular, every nonzero finitely generated right ideal of \(A\) has GK dimension \(\GKdim A\).
\end{proposition}
\begin{proof}
Fix \(0\ne a\in H\), and let \(F\subseteq A\) be a finite-dimensional subspace containing \(1_H\).
By Lemma~\ref{xxlem2.1}, the right coideals generated by the elements of a basis of \(F\) are finite-dimensional and contained in \(A\).
Their sum \(X\) is a finite-dimensional right coideal with \(F\subseteq X\subseteq A\).
Since \(\Delta\) is multiplicative and \(A\) is a subalgebra, \(X^n\) is a finite-dimensional right coideal contained in \(A\) for each \(n\ge1\).

If \(H\) is commutative, set \(K_a=t_a\) by
Proposition~\ref{prop:commutative-coideal}. Otherwise, set \(K_a=t_a g\),
where \(g=\udim({}_H H)\), by Theorem~\ref{thm:coideal}. In both cases,
\[
\dim_{\Bbbk}F^n\le\dim_{\Bbbk}X^n\le K_a\dim_{\Bbbk}(aX^n),
\]
where \(K_a\) is independent of \(F\) and \(n\).
The space \(\Bbbk a\) generates the right \(A\)-module \(aA\).
Taking growth exponents and then the supremum over \(F\) gives
\(\GKdim A\le\GKdim((aA)_A)\).
The surjective right \(A\)-module map \(A\to aA\), \(b\mapsto ab\), gives the reverse inequality.
For a nonzero finitely generated right ideal \(I\) of \(A\), choose \(0\ne a\in I\) and apply monotonicity to \(aA\subseteq I\subseteq A\).
\end{proof}

When \(A\) is noetherian, the right GK-homogeneity just established allows us to apply Lemma~\ref{lem:minimal} and compare the minimal prime factors of \(A\).

\begin{corollary}
Let \(H\) and \(A\) be as in Proposition~\ref{prop:coideal-subalgebra-growth}.
\begin{enumerate}
\item[(1)] If \(A\) is left and right noetherian, then
\[
\GKdim(A/P)=\GKdim A\qquad(P\in\MinSpec A).
\]
\item[(2)] If \(A\) is affine and commutative, then \(A\) is equidimensional
and has no embedded associated primes. More precisely,
\[
\operatorname{Ass}_A(A)=\MinSpec A,\qquad
\operatorname{Kdim}(A/P)=\operatorname{Kdim}A
\quad(P\in\MinSpec A).
\]
In particular, these conclusions hold for every affine right coideal
subalgebra containing \(1_H\) of a commutative Hopf algebra \(H\).
\end{enumerate}
\end{corollary}
\begin{proof}
For (1), suppose that \(A\) is left and right noetherian. Then every right ideal of \(A\) is finitely generated. Proposition~\ref{prop:coideal-subalgebra-growth} therefore gives the hypothesis of Lemma~\ref{lem:minimal} for \(R=A\).

For (2), suppose that \(A\) is affine and commutative. Then \(A\) is noetherian, and GK dimension agrees with Krull dimension for \(A\) and its prime factors, so (1) gives equidimensionality. If \(P\) is an associated prime of \(A\), write \(P=\ann_A(a)\) for some \(0\ne a\in A\). The isomorphism \(A/P\cong aA\) of right \(A\)-modules gives \(\GKdim(A/P)=\GKdim A\) by Proposition~\ref{prop:coideal-subalgebra-growth}. A prime properly contained in \(P\) would extend any prime chain above \(P\) by one step, forcing the Krull dimension of \(A/P\) to be strictly smaller than that of \(A\). Thus \(P\) is minimal. Conversely,
every minimal prime of a commutative noetherian ring is associated.
\end{proof}

\subsection{Filtered dimensions of right ideals and quotients}

Theorem~\ref{thm:coideal} also gives bounds in each degree for the induced filtrations on a right ideal \(I\) and on the quotient right module \(H/I\).

\begin{proposition}\label{prop:filtered-right-ideals}
Let \(H\) satisfy the hypotheses of Theorem~\ref{thm:coideal}. Let \(I\) be a right ideal, choose \(0\ne a\in I\), and let \(X\) be a finite-dimensional right coideal containing \(1_H\) and \(a\). Write \(K_a=t_a g\). Then, for \(n\ge2\),
\begin{align*}
\dim_{\Bbbk}(I\cap X^n)&\ge K_a^{-1}\dim_{\Bbbk}X^{n-1},\\
\dim_{\Bbbk}\bigl((X^n+I)/I\bigr)
&\le\dim_{\Bbbk}X^n-K_a^{-1}\dim_{\Bbbk}X^{n-1}.
\end{align*}
If \(\dim_{\Bbbk}X^{n-1}/\dim_{\Bbbk}X^n\to1\), then
\[
\liminf_{n\to\infty}
\frac{\dim_{\Bbbk}(I\cap X^n)}{\dim_{\Bbbk}X^n}
\ge K_a^{-1}.
\]
\end{proposition}
\begin{proof}
The space \(X^{n-1}\) is a finite-dimensional right coideal, and \(aX^{n-1}\subseteq I\cap X^n\). Theorem~\ref{thm:coideal} gives the first inequality. The second follows from \((X^n+I)/I\cong X^n/(I\cap X^n)\) as vector spaces. Dividing the first inequality by \(\dim_{\Bbbk}X^n\) gives the assertion about the lower limit.
\end{proof}

For a minimal prime of a semiprime Hopf algebra, the left multiplier can be chosen to annihilate the prime. This gives a lower bound for the image in the prime factor in the same filtration degree.

\begin{corollary}\label{cor:semiprime-filtered}
Let \(H\) be a semiprime left and right noetherian Hopf algebra with minimal prime ideals \(P_1,\ldots,P_s\). Write \(q_i:H\to H/P_i\) for the quotient map and put \(g=\udim({}_H H)\). There exist nonzero \(a_1,\ldots,a_s\in H\) such that every finite-dimensional right coideal \(W\subseteq H\) satisfies
\[
\dim_{\Bbbk}q_i(W)\ge \frac{\dim_{\Bbbk} W}{t_{a_i}g}
\qquad(1\le i\le s).
\]
Set \(K=g\max_{1\le i\le s} t_{a_i}\). For every finite-dimensional right
coideal \(X\) containing \(1_H\),
\[
K^{-1}\dim_{\Bbbk}X^n
\le \frac{\dim_{\Bbbk}X^n}{t_{a_i}g}
\le \dim_{\Bbbk}\bigl((X^n+P_i)/P_i\bigr)
\le \dim_{\Bbbk}X^n
\]
for all \(1\le i\le s\) and \(n\ge1\), with the same \(K\) for every such \(X\).
\end{corollary}
\begin{proof}
Set \(\displaystyle J_i=\bigcap_{j\ne i}P_j\), with the empty intersection taken to be \(H\). By the incomparability of the minimal primes and the primality of \(P_i\), the product of the other minimal primes is contained in \(J_i\) and is not contained in \(P_i\). In particular, \(J_i\ne0\). Since \(H\) is semiprime, \(J_iP_i\subseteq J_i\cap P_i=0\).

Choose \(0\ne a_i\in J_i\). Then \(a_iP_i=0\), so left multiplication by \(a_i\) induces a surjective linear map \(q_i(W)\to a_iW\), given by \(q_i(w)\mapsto a_iw\). As in Corollary~\ref{cor:homogeneity}, \(H\) satisfies the hypotheses of Theorem~\ref{thm:coideal}. Applying that theorem gives
\[
\dim_{\Bbbk}q_i(W)\ge \dim_{\Bbbk}(a_iW)\ge \frac{\dim_{\Bbbk}W}{t_{a_i}g}.
\]
For the last assertion, take \(W=X^n\), which is a right coideal by
multiplicativity of \(\Delta\), and use the quotient map for the upper bound.
\end{proof}

Thus for semiprime \(H\) one may take \(m=1\) in
Theorem~\ref{thm:growth-minimal} for the minimal primes, with the same
\(K\) for all of them and for every generating subcoalgebra \(X\) as in
that theorem.

\begin{example}
Suppose \(\operatorname{char}\Bbbk=p>0\) and let \(H=\Bbbk C_p\otimes\Bbbk[z]\), where \(x\) generates \(C_p\) and \(z\) is primitive. Set \(a=(\displaystyle\sum_{j=0}^{p-1}x^j)\otimes1\), \(I=aH\), and \(X=\Bbbk C_p\otimes\operatorname{span}_{\Bbbk}\{1,z\}\). Then \(X\) is a finite-dimensional subcoalgebra, and \(X^n=\Bbbk C_p\otimes\operatorname{span}_{\Bbbk}\{1,z,\ldots,z^n\}\). Since \(ax^j=a\) for every \(j\), where \(x\) is identified with \(x\otimes1\), one obtains
\[
\dim_{\Bbbk} X^n=p(n+1),\quad
\dim_{\Bbbk}(I\cap X^n)=n+1,\quad
\dim_{\Bbbk}\bigl((X^n+I)/I\bigr)=(p-1)(n+1).
\]
Thus the ideal occupies a fraction \(1/p\) of each filtered piece, and the quotient has the same GK dimension as \(H\).
\end{example}

\subsection{Groupoid algebras as weak Hopf algebras}\label{subsec:groupoid}

Groupoids with finitely many objects give a class of weak Hopf algebras
for which the coideal estimate can be adapted. The source
idempotents of the multiplier determine which part of the coideal can
contribute to the product.

Let \(\mathcal G\) be a groupoid with a finite nonempty object set \(\mathcal G_0\) and arrow set \(\mathcal G_1\). For an arrow \(\alpha\), write \(s(\alpha)\) and \(t(\alpha)\) for its source and target. The product \(\alpha\beta\) is the composite when \(s(\alpha)=t(\beta)\) and is zero otherwise. With \(e_v\) denoting the identity arrow at \(v\), the groupoid algebra \(H=\Bbbk\mathcal G\) has unit \(\displaystyle\sum_{v\in\mathcal G_0}e_v\) and the weak Hopf structure
\[
\Delta(\alpha)=\alpha\otimes\alpha,\qquad
\varepsilon(\alpha)=1,\qquad S(\alpha)=\alpha^{-1}.
\]
In particular, \(\Delta(1_H)=\displaystyle\sum_{v\in\mathcal G_0}e_v\otimes e_v\). For the classical finite groupoid construction, see \cite[Example~2.1.4(a)]{NVGroupoid}. The finite-object formulation is given in \cite[Definition~4.10]{CHWW}.

For \(0\ne a\in H\), write \(S_a=\operatorname{supp}(a)\) for its support in
the arrow basis. Since \(\Delta(\alpha)=\alpha\otimes\alpha\) for every arrow
\(\alpha\), we have \(t_a=|S_a|\). Let
\(s(S_a)=\{s(\alpha):\alpha\in S_a\}\), and define
\[
e_a=\sum_{v\in s(S_a)}e_v,\qquad
\tau_a=\max_{v\in\mathcal G_0}|\{\alpha\in S_a:t(\alpha)=v\}|.
\]
Left multiplication by the idempotent \(e_a\) projects onto the span of
arrows whose targets lie in \(s(S_a)\). Since \(a=ae_a\), left
multiplication by \(a\) has the same image on \(W\) and on \(e_aW\).

The bound below comes from counting how many input arrows can contribute to the coefficient of a fixed output arrow under left multiplication by \(a\).

\begin{proposition}\label{prop:groupoid-estimate}
For every finite-dimensional right coideal \(W\subseteq\Bbbk\mathcal G\),
\[
\dim_{\Bbbk}(e_aW)\le\tau_a\dim_{\Bbbk}(aW)\le t_a\dim_{\Bbbk}(aW).
\]
\end{proposition}
\begin{proof}
Applying the arrow coordinate functionals to the second tensor factor of \(\Delta(W)\subseteq W\otimes H\) shows that \(W=\Bbbk X\) for a finite set \(X\) of arrows. Then \(e_aW=\Bbbk X_a\), where \(X_a=\{\beta\in X:t(\beta)\in s(S_a)\}\). For each \(\beta\in X_a\), at least one term of \(a\) is composable with \(\beta\), and right cancellation makes all such products distinct. Hence \(a\beta\ne0\).

Put \(r=\dim_{\Bbbk}(aW)\). Choose \(r\) arrow coordinates whose restrictions form a basis of \((aW)^*\), which is possible because the coordinates separate points of \(aW\). For each \(\beta\in X_a\), at least one selected coordinate of \(a\beta\) is nonzero. For a fixed selected arrow \(\gamma\), a nonzero coefficient at \(\gamma\) requires \(\gamma=\alpha\beta\) with \(\alpha\in S_a\) and \(t(\alpha)=t(\gamma)\). Each such \(\alpha\) gives at most one \(\beta=\alpha^{-1}\gamma\). Therefore \(|X_a|\le r\tau_a\), and \(\tau_a\le |S_a|\) gives the second inequality.
\end{proof}

If \(\mathcal G\) has one object with arrow group \(G\), then \(H=\Bbbk G\), \(e_a=1_H\), and \(\tau_a=t_a=|\operatorname{supp}(a)|\). Hence Proposition~\ref{prop:groupoid-estimate} gives
\[
\dim_{\Bbbk}W\le t_a\dim_{\Bbbk}(aW).
\]
When \(G\) is finite and \(W=\Bbbk G\), this is the regular-action case of the permutation-module inequality of Goldstein, Guralnick, and Isaacs~\cite[Theorem~B]{GGI}.

\begin{example}
In the pair groupoid on \(m\ge2\) objects, the arrow from \(j\) to \(i\) corresponds to the matrix unit \(E_{ij}\). Taking \(a=E_{11}\) and \(W=\Bbbk E_{22}\) gives \(W\ne0\) and \(aW=0\). Thus a bound of the form \(\dim_{\Bbbk}W\le C_a\dim_{\Bbbk}(aW)\) for all
finite-dimensional right coideals fails even for a connected groupoid. For \(1\le q\le m\), take \(\displaystyle a=\sum_{j=1}^q E_{1j}\) and \(W=\mathrm{M}_m(\Bbbk)\). Here \(\tau_a=q\), \(\displaystyle e_a=\sum_{j=1}^q E_{jj}\), and \(aW\) consists of the matrices supported in the first row. Consequently \(\dim_{\Bbbk}(e_aW)=qm=q\dim_{\Bbbk}(aW)\).
\end{example}

For a connected groupoid, the filtration obtained from an isotropy group has matrix rows of equal dimension. The projection \(e_a\) therefore retains a fixed positive proportion of each filtered piece, which gives GK-homogeneity via Proposition~\ref{prop:groupoid-estimate}.

\begin{corollary}\label{cor:groupoid-growth}
If \(\mathcal G\) is connected, every nonzero finitely generated left or right ideal of \(H=\Bbbk\mathcal G\) has GK dimension \(\GKdim H\). If \(H\) is also left and right noetherian, then \(\GKdim(H/P)=\GKdim H\) for every \(P\in\MinSpec H\).
\end{corollary}
\begin{proof}
Fix a base object \(o\), put \(\Gamma=\operatorname{Aut}_{\mathcal G}(o)\) and \(m=|\mathcal G_0|\), and choose arrows \(p_v:o\to v\). The assignment \(\alpha\mapsto E_{uv}(p_u^{-1}\alpha p_v)\) for \(\alpha:v\to u\) identifies \(H\) with \(\mathrm{M}_m(\Bbbk\Gamma)\) as an algebra. Let \(V\subseteq\Bbbk\Gamma\) be spanned by a finite set of group elements containing the identity. Under this identification, put \(X=\mathrm{M}_m(V)\). Then \(X^n=\mathrm{M}_m(V^n)\) is spanned by arrows, hence is a finite-dimensional right coideal. Since \(e_a\) selects \(|s(S_a)|\) rows, Proposition~\ref{prop:groupoid-estimate} gives
\[
\dim_{\Bbbk}(aX^n)\ge \frac{|s(S_a)|}{m\tau_a}\dim_{\Bbbk}X^n
\qquad(n\ge1).
\]
Every finite-dimensional subspace of \(H\) is contained in some such \(X\). Taking growth exponents gives \(\GKdim((aH)_H)=\GKdim H\) for \(0\ne a\in H\). Any nonzero finitely generated right ideal contains such an \(aH\), and arrow inversion gives the assertion for left ideals. If \(H\) is left and right noetherian, Lemma~\ref{lem:minimal} applies.
\end{proof}

The connected components of a finite-object groupoid give a finite direct sum of weak Hopf algebras. Suppose that \(H=\Bbbk\mathcal G\) is left and right noetherian with \(d=\GKdim H<\infty\). A connected component algebra is a matrix algebra over \(\Bbbk\Gamma\) for its isotropy group \(\Gamma\), and its GK dimension is \(\GKdim\Bbbk\Gamma\), since \(\mathrm M_m(V)^n=\mathrm M_m(V^n)\) for the subspaces \(V\) used above.

Every finite-dimensional subspace of \(\Bbbk\Gamma\) lies in \(\Bbbk\Lambda\) for some finitely generated subgroup \(\Lambda\le\Gamma\). Thus \(\GKdim\Bbbk\Gamma\) is the supremum of \(\GKdim\Bbbk\Lambda\) over these subgroups. For each such \(\Lambda\), the growth function of \(\Bbbk\Lambda\) with respect to the span of a finite symmetric generating set containing the identity counts the elements of the corresponding word balls. The bound \(\GKdim\Bbbk\Lambda\le d\) implies polynomial growth, so \(\Lambda\) is virtually nilpotent by Gromov's theorem~\cite{GromovGrowth}. Bass's formula~\cite{BassGrowth} and invariance of the growth degree under passage to a finite-index subgroup give \(\GKdim\Bbbk\Lambda\in\mathbb Z_{\ge0}\). The supremum is therefore an integer as well.

By Corollary~\ref{cor:groupoid-growth}, each component algebra is GK-homogeneous. For each integer \(i\) with \(0\le i\le d\), let \(H_i\) be the sum of the components of GK dimension \(i\). A one-sided ideal of this finite direct sum is the sum of its component ideals, and its GK dimension is the maximum of the dimensions of its nonzero component ideals. Hence each nonzero \(H_i\) is a GK-homogeneous weak Hopf algebra of GK dimension \(i\), and \(\displaystyle H=\bigoplus_{i=0}^d H_i\). This gives the decomposition asked for by Rogalski, Won and
Zhang~\cite[Question~8.2]{RWZ} in the groupoid-algebra case. Their later
result gives a decomposition into GK-homogeneous weak Hopf algebras
when the weak Hopf algebra is finite as a module over its affine
centre \cite{RWZIntegrals}.

\subsection*{Funding}
Jingheng Zhou was partially supported by NSFC (No. 12301053).

\end{document}